\documentclass[11pt,reqno]{amsart}
\usepackage[T1]{fontenc}
\usepackage{lmodern,amssymb,microtype}
\usepackage[letterpaper,textwidth=6.22in,textheight=8.64in,centering]{geometry}
\usepackage[hidelinks]{hyperref}

\newcommand{\authorname}{Xinyu Du}
\hypersetup{pdftitle={Sharp conductor bounds for traces of reflexive ideals},
  pdfauthor={\authorname},pdfkeywords={trace ideal, reflexive ideal, conductor, minimal multiplicity}}
\newtheorem{theorem}{Theorem}[section]
\newtheorem{proposition}[theorem]{Proposition}
\newtheorem{lemma}[theorem]{Lemma}
\newtheorem{corollary}[theorem]{Corollary}
\theoremstyle{definition}
\newtheorem{example}[theorem]{Example}
\numberwithin{equation}{section}
\DeclareMathOperator{\tr}{tr}
\DeclareMathOperator{\End}{End}
\DeclareMathOperator{\Hom}{Hom}
\DeclareMathOperator{\Ann}{Ann}
\DeclareMathOperator{\edim}{edim}
\newcommand{\fm}{\mathfrak m}
\newcommand{\fn}{\mathfrak n}
\newcommand{\fc}{\mathfrak c}
\newcommand{\ZZ}{\mathbb Z}
\newcommand{\doi}[1]{\href{https://doi.org/#1}{\nolinkurl{doi:#1}}}
\newcommand{\arxivref}[1]{\href{https://arxiv.org/abs/#1}{\nolinkurl{arXiv:#1}}}

\title[Conductor bounds for traces of reflexive ideals]{Sharp conductor bounds\\ for traces of reflexive ideals}
\author{\authorname}
\date{December 2, 2026}

\begin{document}
\begin{abstract}
Let \(I\) be a reflexive ideal containing a nonzerodivisor in a
one-dimensional reduced Cohen--Macaulay local ring with finite normalization,
and let \(L\) be its trace. If the conductor has colength \(h\), we prove that
the length of \(L^{**}/L\) is at most \(\max\{0,h-4\}\), and at most
\(\max\{0,h-5\}\) when the ring has minimal multiplicity. Both bounds are
attained at every positive value by complete numerical semigroup rings over
an arbitrary field. In particular, minimal multiplicity does not force the
trace of a reflexive ideal to be reflexive, answering a question of Lindo,
Maitra and Zhang. We also show that the defect module is preserved, up to
restriction of scalars, on blowing up a stable maximal ideal. In contrast
to the conductor bound, even at fixed multiplicity and embedding dimension
six, the defect can be a cyclic module of unbounded Loewy length.
\end{abstract}
\maketitle

\section{Introduction}

For a finite module \(M\) over a commutative Noetherian ring \(R\), its trace
is the ideal
\[
   \tr_R(M)=\sum_{f\in M^*} f(M),\qquad M^*=\Hom_R(M,R).
\]
Dao, Maitra and Sridhar asked whether \(\tr_R(I)\) is reflexive whenever
\(I\) is a reflexive ideal of a one-dimensional Cohen--Macaulay local ring
\cite[Question~7.17]{DMS}. Lindo, Maitra and Zhang gave a counterexample
in the numerical semigroup ring \(k[[t^7,t^8,t^9,t^{11}]]\)
\cite[Theorem~4.2]{LMZ}. That ring has multiplicity seven and embedding
dimension four. The same authors asked whether the answer changes when
the ring has minimal multiplicity \cite[Question~4.3]{LMZ}.

We consider the size of the cokernel of the natural map from the trace
to its double dual. Let \((R,\fm,k)\) be a one-dimensional reduced
Cohen--Macaulay local ring whose normalization \(V\) in the total quotient
ring is module-finite. Write
\[
  \fc_R=R:V,\qquad h(R)=\ell_R(R/\fc_R).
\]
An ideal is \emph{regular} if it contains a nonzerodivisor. For a regular
ideal \(I\), put \(L=\tr_R(I)\) and set
\[
  D_R(I)=L^{**}/L,\qquad \delta_R(I)=\ell_R(D_R(I)).
\]
Here \(L\to L^{**}\) is the evaluation map. It is injective, and is an
isomorphism at every minimal prime, so \(D_R(I)\) has finite length.
We use the same notation for regular fractional ideals. Multiplication
of \(I\) by a unit of the total quotient ring does not change its trace.

\begin{theorem}\label{thm:main}
Let \(R\) be as above, let \(I\) be a reflexive regular ideal, and put
\(h=h(R)\). Then
\begin{align}
  \delta_R(I)&\le \max\{0,h-4\}; \label{eq:general}\\
  \delta_R(I)&\le \max\{0,h-5\}
     \quad\text{if \(R\) has minimal multiplicity}. \label{eq:minimal}
\end{align}
For every field \(k\) and integer \(d\ge1\), there are complete numerical
semigroup rings over \(k\) and reflexive regular ideals with
\((h,\delta_R(I))=(d+4,d)\) in \eqref{eq:general} and
\((h,\delta_R(I))=(d+5,d)\) in \eqref{eq:minimal}.
In the latter case \(I\) can be chosen to be a self-dual rank-one Ulrich
module.
\end{theorem}

In dimension one, minimal multiplicity means \(e(R)=\mu_R(\fm)\), where
\(e(R)\) is the Hilbert--Samuel multiplicity and
\(\mu_R(M)=\dim_k(M/\fm M)\). An Ulrich module here means a maximal
Cohen--Macaulay module \(M\) with \(e_{\fm}(M)=\mu_R(M)\); self-duality
means \(M\cong M^*\).
The case \(d=1\) in \eqref{eq:minimal} answers the minimal multiplicity
question negatively. In an example of multiplicity six, the missing
class in the trace is represented by \(t^{16}\)
(Example~\ref{ex:six}).

Under the hypotheses that the residue field is infinite and \(V\) is a
discrete valuation ring, \cite[Theorems~1.3 and~1.4]{LMZ} give vanishing
in the relevant small colengths. Their proof compares ideals between the
conductor and the maximal ideal. We retain the lengths on both sides of
the defect: if \(L\ne L^{**}\), then \(\ell_R(L/\fc_R)\ge3\), while
\(\ell_R(R/L^{**})\) is at least one in general and at least two at
minimal multiplicity. The lower estimate uses the dual of a normalized
copy of \(I\). This allows us to choose generators on all the branches at
once; neither a single branch nor an infinite residue field is required in
Theorem~\ref{thm:main}.

The multiplicity of the examples attaining \eqref{eq:minimal} grows with
\(d\). The next result shows that growth in multiplicity is unnecessary
for unbounded defect.

\begin{theorem}\label{thm:fixed}
Let \(k\) be a field. For every positive integer \(q\) relatively prime
to six, there is a complete numerical semigroup ring \((T_q,\fn,k)\)
and a self-dual reflexive ideal \(M_q\), Ulrich of rank one, such that
\[
   e(T_q)=\edim(T_q)=6,\qquad
   \ell_{T_q}(T_q/\fn^{j+1})=1+6j\quad (j\ge0).
\]
There is a quotient map \(T_q\to k[z]/(z^q)\) for which
\(D_{T_q}(M_q)\cong k[z]/(z^q)\) as \(T_q\)-modules. In particular both
the length and the Loewy length of the defect are unbounded with the
Hilbert--Samuel function fixed.
\end{theorem}

Section~\ref{sec:bound} proves the inequalities and
Section~\ref{sec:examples} gives the equality cases. In
Section~\ref{sec:blowup} we refine \eqref{eq:minimal} for successive
blowups of numerical semigroup rings. Section~\ref{sec:fixed} proves
Theorem~\ref{thm:fixed}.

\section{Counting lengths on either side of the defect}\label{sec:bound}

All colons are taken in the total quotient ring \(Q\) of \(R\).
A regular fractional ideal is a finite \(R\)-submodule \(P\) of \(Q\)
with \(PQ=Q\). Localizing a map \(P\to R\) identifies it with
multiplication by an element of \(Q\). Consequently,
\begin{equation}\label{eq:colons}
   P^*= R:P,\qquad P^{v_R}:=R:(R:P)=P^{**},\qquad
   \tr_R(P)=P(R:P).
\end{equation}
Under these identifications evaluation is the inclusion \(P\subseteq P^{v_R}\).
The operation \(v_R\) preserves inclusions. In particular \(R:P\) is
reflexive: its dual is \(P^{v_R}\), and \(R:P^{v_R}=R:P\) follows
directly from the definition of \(P^{v_R}\).
These standard descriptions are also recorded in
\cite[Propositions~2.1 and~2.3]{LMZ}.

We record two facts about normalization. Since \(V\) is finite over \(R\),
the conductor \(\fc=\fc_R\) contains a nonzerodivisor (clear the
denominators of a set of generators of \(V\)). The ring \(V\) is a finite
product of semilocal Dedekind domains. Every regular ideal of \(V\) is
therefore invertible and, since \(V\) is semilocal, principal. In
particular \(\fc=\gamma V\) for a nonzerodivisor \(\gamma\), whence
\begin{equation}\label{eq:conductor}
  R:\fc=\gamma^{-1}(R:V)=V .
\end{equation}

\begin{lemma}\label{lem:generic}
If \(k\) is infinite and \(P\) is a regular ideal of \(R\), there is
a nonzerodivisor \(a\in P\) such that \(aV=PV\).
\end{lemma}
\begin{proof}
For each maximal ideal \(\mathfrak p\) of \(V\), the invertible ideal
\(PV\) has one-dimensional fiber over \(V/\mathfrak p\).
The map \(P/\fm P\to PV/\mathfrak p PV\) has nonzero image:
the image of \(P\) generates that fiber. Its kernel is a proper
\(k\)-subspace. Choose a class outside the union of these finitely many
kernels. A representative \(a\) generates \(PV\) at every maximal ideal
of \(V\), hence generates \(PV\). It is regular because \(PV\) contains
a nonzerodivisor.
\end{proof}

\begin{lemma}\label{lem:reduction}
Let \(x\in\fm\) be regular and suppose that \(\fm V=xV\). Then
\(e(R)=\ell_R(R/xR)\), and \(R\) has minimal multiplicity if and only if
\(\fm^2=x\fm\).
\end{lemma}
\begin{proof}
The powers of \(x^{-1}\fm\) form an ascending chain of \(R\)-submodules of
\(V\), since \(1\in x^{-1}\fm\). As \(V\) is finite, the chain stabilizes.
Thus \(\fm^{s+1}=x\fm^s\) for some \(s\). For \(i\ge s\) we have
\(x^iR\subseteq\fm^i\subseteq x^{i-s}R\). Comparing lengths and
using \(\ell_R(R/x^jR)=j\ell_R(R/xR)\) proves the multiplicity formula.

Now \(x\notin\fm^2\): otherwise \(x\in x^2V\), contrary to \(xV\ne V\).
Consequently
\[
 \ell_R\big(\fm/(xR+\fm^2)\big)=\mu_R(\fm)-1,\qquad
 \ell_R(\fm/xR)=e(R)-1.
\]
The two lengths agree precisely when \(\fm^2\subseteq xR\). Since
\(x\notin\fm^2\), no unit multiple of \(x\) belongs to \(\fm^2\); the
last containment is therefore equivalent to \(\fm^2=x\fm\).
\end{proof}

\begin{proof}[Proof of the bounds in Theorem~\ref{thm:main}]
First assume \(k\) is infinite. Apply Lemma~\ref{lem:generic} to \(I\).
Put \(A=a^{-1}I\) with \(aV=IV\), and \(J=R:A\). Since \(I\) is
reflexive and \(1\in A\subseteq V\), we have
\begin{equation}\label{eq:normalize}
  A=R:J,\qquad \fc\subseteq J\subseteq L=AJ\subseteq R,\qquad A\fc=\fc .
\end{equation}
The ideal \(J\) is reflexive by \eqref{eq:colons}. We may suppose
\(D_R(I)\ne0\), so \(L\) is proper and not reflexive. Choose a regular
element \(x\in J\) such that \(JV=xV\). Since
\((x^{-1}\fc)J\subseteq\fc\), we have
\begin{equation}\label{eq:xA}
   \fc\subseteq x(R:J)=xA .
\end{equation}

If \(J=\fc\), then \(L=\fc=R:V\) is reflexive. If \(\ell_R(J/\fc)=1\),
then \(x\notin\fc\), since otherwise \(J\subseteq xV\subseteq\fc\).
Hence \(J=\fc+xR\), and \eqref{eq:xA} gives \(L=\fc+xA=xA\).
This too is reflexive. We conclude that \(\ell_R(J/\fc)\ge2\).
Also \(J\subsetneq L\), as \(J\) is reflexive but \(L\) is not. Thus
\begin{equation}\label{eq:bottom}
    \ell_R(L/\fc)\ge3 .
\end{equation}

For the other end of the interval consider
\[
   U=R\cap xV=R:(R+x^{-1}\fc).
\]
The equality follows from \eqref{eq:conductor}, so \(U\) is reflexive.
By \eqref{eq:normalize}, \(L=AJ\subseteq U\). Since \(x\in\fm\) and
\(V\) is integral over \(R\), \(xV\) is proper. We have proved
\begin{equation}\label{eq:upperchain}
      L^{v_R}\subseteq U\subseteq\fm .
\end{equation}
At minimal multiplicity the last inclusion must be strict. Indeed, if
\(U=\fm\), then \(\fm V=xV\), so \(\fm^2=x\fm\) by
Lemma~\ref{lem:reduction}. For each \(y\in\fm\), it follows that
\((y/x)L\subseteq x^{-1}\fm^2\subseteq R\). But
\[
    R:L=(R:J):A=A:A ,
\]
so every element of \(R:L\) preserves \(AJ=L\). Since \(x\in J\subseteq L\),
we get \(y\in L\). This would give \(L=\fm=U\), a contradiction.
Combining \eqref{eq:bottom} and \eqref{eq:upperchain} in
\[
   h=\ell_R(L/\fc)+\delta_R(I)+\ell_R(R/L^{v_R})
\]
proves the two bounds when \(k\) is infinite.

For arbitrary \(k\), pass to the faithfully flat local extension
\(R'=R[X]_{\fm R[X]}\) with residue field \(k(X)\). Its normalization
is \(V'=V\otimes_R R'\): this is a localization of the normal ring
\(V[X]\), is finite over \(R'\), and agrees with \(R'\) after inverting
the regular element \(\gamma\in\fc\). Since
\(\fc=\Ann_R(V/R)\) and \(V/R\) is finite, flatness gives
\(\Ann_{R'}(V'/R')=\fc R'\) (apply flatness to the annihilator of a
finite list of generators). Duals of finite modules commute with this
base change because the modules are finitely presented. The same is true
of biduality maps and of the images of evaluation maps. In particular
\(I R'\) is reflexive and \(D_{R'}(IR')=D_R(I)\otimes_R R'\).
Every simple factor \(k\) in a finite-length module becomes a simple
factor \(k(X)\). Thus the two lengths under consideration and the
Hilbert--Samuel function are unchanged. In particular \(R'\) is again
one-dimensional, is Cohen--Macaulay by flatness and the presence of a
regular parameter, and has minimal multiplicity if \(R\) does.
The inequalities descend to \(R\).
\end{proof}

There is also a relative conductor interpretation. For
\(E=\End_R(I)=I:I\), reflexivity gives \(R:L=(R:(R:I)):I=E\). Hence
\begin{equation}\label{eq:endcondition}
       D_R(I)=\frac{R:E}{\tr_R(I)}
             =\frac{\tr_R(E)}{\tr_R(I)} .
\end{equation}
Indeed, \(R:E\) is an \(E\)-ideal and equals \(\tr_R(E)=E(R:E)\).
Thus the bounds measure the difference between the trace of \(I\)
and the conductor of its endomorphism ring. The criterion for that
difference to vanish is \cite[Corollary~5.7]{LMZ};
see also \cite[Corollary~5.3]{LMZ} for the reflexive hull of a trace.

\section{The equality cases}\label{sec:examples}

We construct both families with the same set of exponents. Fix a field
\(k\), integers \(d\ge1\) and \(n\ge2d+4\), and let \(V=k[[t]]\). Put
\[
   E=\{0,1,2\}\ \cup\ \{2j+2:1\le j\le d\}.
\]
In particular \(\max E\le n-2\). For \(p\ge1\), let \(b=pn\), \(c=b+n\),
and define
\begin{align*}
 H_p&=\{in:0\le i<p\}\ \cup\ (b+E)\ \cup\ \{j\in\ZZ:j\ge c\},\\
 R_p&=k[[t^{H_p}]],\qquad
 A=k\oplus kt\oplus t^nV,\qquad I_p=t^b A .
\end{align*}
Here \(k[[t^{H_p}]]\) consists of all power series supported in \(H_p\);
the direct sums are over \(k\). The monoid property is immediate: a
positive exponent added to an element of \(b+E\) reaches the tail
\([c,\infty)\), and every multiple of \(n\) is in \(H_p\).

\begin{proposition}\label{prop:family}
The conductor of \(R_p\) is \(C_p=t^cV\) and \(h(R_p)=p+d+3\).
The ideal \(I_p\) is self-dual and reflexive. Its trace \(L_p\) satisfies
\begin{align*}
 L_p&= kt^b\oplus kt^{b+1}\oplus kt^{b+2}\oplus C_p,\\
 L_p^{v_{R_p}}&=R_p\cap t^bV,\qquad D_{R_p}(I_p)\cong k^{\oplus d}
                          \quad\text{as \(R_p\)-modules}.
\end{align*}
For \(p\ge2\), the ring \(R_p\) has minimal multiplicity \(n\), and
\(I_p\) is an Ulrich module of rank one.
\end{proposition}
\begin{proof}
For each residue class modulo \(n\), choose its least representative
in \(H_p\). The corresponding \(n\) monomials are a free basis of \(R_p\)
over \(k[[t^n]]\), as is seen by separating the terms of each power
series by their residue classes. Thus \(R_p\) is a one-dimensional
complete local domain with residue field \(k\). Its fraction field is
\(k((t))\) because \(t^cV\subseteq R_p\); its normalization is \(V\),
which is finite over \(k[[t^n]]\). Since \(c-1\notin H_p\), for every
integer \(u\) one has
\begin{equation}\label{eq:tail}
          R_p:t^uV=t^{c-u}V .
\end{equation}
Indeed, a nonzero Laurent series of order \(s\) takes \(t^uV\) onto
\(t^{s+u}V\). If \(s+u<c\), that ideal contains \(t^{c-1}\notin R_p\).
Taking \(u=0\) gives the conductor, and counting exponents below \(c\)
gives \(h(R_p)=p+|E|=p+d+3\).

Write \(\fm_p\) for the maximal ideal of \(R_p\). Since
\(\fm_p I_p\subseteq t^cV\subseteq I_p\), the space \(I_p\) is indeed
an \(R_p\)-ideal. By \eqref{eq:tail}, \(R_p:I_p\subseteq R_p:C_p=V\).
A series \(f\in V\) belongs to \(R_p:I_p\) precisely when
\(t^bf,t^{b+1}f\in R_p\). A nonzero coefficient at \(t^j\), with
\(j<n\), is permissible precisely when \(j,j+1\in E\): the first
condition already gives \(j\le n-2\). The only such \(j\) are \(0,1\).
All \(j\ge n\) are permissible. These tests apply coefficient by
coefficient since multiplication by a single monomial translates the
support. Therefore
\[
           R_p:I_p=A,\qquad R_p:A=t^b A=I_p.
\]
The second equality also follows by scaling the first, since \(I_p=t^bA\).
This proves both reflexivity and self-duality.

By \eqref{eq:colons}, \(L_p=t^b A^2\), which gives the asserted expression
for \(L_p\). To find \(R_p:L_p\) one must now test the three shifts
\(b,b+1,b+2\). Of the two possible exponents \(0,1\) below \(n\) that
pass the first two tests, \(1\) fails the third because \(3\notin E\).
Thus
\[
      R_p:L_p=k\oplus t^nV,\qquad
      L_p^{v_{R_p}}=R_p\cap (R_p:t^nV)=R_p\cap t^b V .
\]
The classes of \(t^{b+2j+2}\), \(1\le j\le d\), form a basis of
\(L_p^{v_{R_p}}/L_p\). Multiplication by \(\fm_p\) takes every one
of them into \(C_p\); hence the quotient is \(k^{\oplus d}\) even as
an \(R_p\)-module.

If \(p\ge2\), translation of the positive exponents by \(-n\) gives
\(\fm_p=t^n R_{p-1}\). In particular \(\fm_p^2=t^n\fm_p\). Since
\(\fm_pV=t^nV\), Lemma~\ref{lem:reduction} and the free basis above
give
\[
    e(R_p)=\mu_{R_p}(\fm_p)=\ell_{R_p}(R_p/t^nR_p)=n.
\]
Also \(R_{p-1}\subseteq k+t^nV\), and \((k+t^nV)I_p=I_p\).
Consequently \(\fm_p I_p=t^n I_p\). The element \(t^n\) is regular
on \(I_p\), so all the successive quotients of its \(\fm_p\)-adic
filtration have length \(\ell_{R_p}(I_p/t^n I_p)\).
It follows that \(e_{\fm_p}(I_p)=\mu_{R_p}(I_p)\), as claimed.
\end{proof}

\begin{proof}[Proof of sharpness in Theorem~\ref{thm:main}]
Take \(p=1\) and \(p=2\) in Proposition~\ref{prop:family}.
In the first case the ring does not have minimal multiplicity:
\(t^{n+1}t^{n+2}\notin t^n\fm_1\), since \(n+3\notin H_1\);
apply Lemma~\ref{lem:reduction} with \(x=t^n\). In the second case
the ring and the ideal have the additional properties asserted in the
theorem.
\end{proof}

\begin{example}\label{ex:six}
Take \(p=2,d=1,n=6\) and write \(V=k[[t]]\). This gives
\[
 \begin{split}
 R&=k[[t^6,t^{13},t^{14},t^{16},t^{21},t^{23}]],\\
 I&=kt^{12}\oplus kt^{13}\oplus t^{18}V .
 \end{split}
\]
For instance, the six consecutive exponents \(18,\ldots,23\) are all in
the semigroup generated by the displayed generators of \(R\), so they
generate the entire tail by successive additions of six. Below \(18\)
the trace of \(I\) contains exactly the exponents \(12,13,14\), while
its double dual also contains \(16\). Thus \(D_R(I)=k\cdot\overline{t^{16}}\),
where the bar denotes the class modulo \(\tr_R(I)\).
In particular \(\delta_R(I)=1\) and
\(\ell_R(R/\fc_R)=6\).
\end{example}

Self-duality in this example should be distinguished from stability of
the ideal. For a stable regular ideal \(J\), Dao and Lindo identify
\(\tr_R(J)\) with \(J^*\) \cite[Proposition~3.10]{DL}. The computation
above shows that neither self-duality nor the Ulrich condition, even
together, forces the trace of a reflexive ideal to be reflexive.

\section{Passage to a blowup}\label{sec:blowup}

Campochiaro, D'Anna and Strazzanti relate nonprincipal reflexive ideals
over a ring of minimal multiplicity to reflexive ideals over
\(\fm:\fm\) \cite[Theorem~5.4]{CDS}; for the corresponding statement
for semigroup ideals see \cite[Theorem~55]{CDG}. We keep track of the
trace and its double dual under the same change of rings. If the blowup
ring \(S\) is semilocal, the notation \(D_S(P)\) still denotes the quotient
of the \(S\)-bidual of the \(S\)-trace by that trace.

\begin{proposition}\label{prop:blowup}
Let \(R\) be a one-dimensional nonregular Noetherian local domain.
Suppose \(\fm^2=x\fm\) with \(0\ne x\in\fm\), and put
\(S=\fm:\fm\). For any nonzero fractional \(S\)-ideal \(P\), one has
\begin{equation}\label{eq:blow}
   P^{v_R}=P^{v_S},\qquad \tr_R(P)=x\,\tr_S(P),\qquad
   D_R(P)\cong D_S(P)
\end{equation}
as fractional ideals for the first two identities and as \(R\)-modules
for the isomorphism. Conversely, a reflexive \(R\)-ideal \(I\) with
\(D_R(I)\ne0\) is itself a reflexive fractional \(S\)-ideal.
\end{proposition}
\begin{proof}
The hypothesis gives \(S=x^{-1}\fm\): one inclusion follows from
\(\fm^2=x\fm\), the other from \(x\in\fm\). This finite birational
extension is the blowup ring \(R[\fm/x]\). We have \(R:S=\fm=xS\),
since \(\fm S=\fm\) and \(S\ne R\) (otherwise \(\fm=xR\)).
For \(u\) in the fraction field, the module \(uP\) is stable under
multiplication by \(S\). Hence \(uP\subseteq R\) if and only if
\(uP\subseteq R:S=xS\). We have proved
\[
                    R:P=x(S:P).
\]
Applying this formula once more, to \(S:P\), gives
\[
 R:(R:P)=x^{-1}\bigl(R:(S:P)\bigr)=S:(S:P).
\]
The trace identity follows from \eqref{eq:colons}. Multiplication by
\(x\) identifies the quotient defining \(D_S(P)\) with the one defining
\(D_R(P)\), proving \eqref{eq:blow}.

For the converse, \(L=\tr_R(I)\) is proper. Thus
\(SL\subseteq S\fm=\fm\subseteq R\), whence \(S\subseteq R:L=I:I\)
by reflexivity of \(I\). Now \(I\) is an \(S\)-module, and the first
identity in \eqref{eq:blow} gives its \(S\)-reflexivity.
\end{proof}

For a numerical semigroup ring, set \(x=t^m\) where \(m\) is the
smallest positive exponent of the semigroup. Under minimal multiplicity,
\(\fm^2=x\fm\) by Lemma~\ref{lem:reduction}. The blowup ring \(S=x^{-1}\fm\)
is again a numerical semigroup ring with residue field \(k\), and both
rings have normalization \(V=k[[t]]\). Applying \(R:P=x(S:P)\) to \(V\)
gives \(\fc_R=x\fc_S\). Therefore
\begin{equation}\label{eq:step}
 h(R)=1+\ell_R(\fm/\fc_R)=1+\ell_R(S/\fc_S)=1+h(S).
\end{equation}
The last equality holds because restriction of scalars preserves the
length of finite-length \(S\)-modules when the residue fields agree.

\begin{corollary}\label{cor:successive}
Let \(R=R^{(0)}\subseteq R^{(1)}\subseteq\cdots\subseteq R^{(r)}\)
be successive blowups at the maximal ideals of numerical semigroup rings.
Suppose that \(R^{(i)}\) is nonregular and has minimal multiplicity for
\(0\le i<r\). Then every nonzero reflexive ideal \(I\) of \(R\) satisfies
\[
                  \delta_R(I)\le \max\{0,h(R)-4-r\}.
\]
For every \(r\ge0\) and every positive value of the right-hand side,
equality occurs.
\end{corollary}
\begin{proof}
If the defect is nonzero, Proposition~\ref{prop:blowup} transports \(I\)
and its defect through all \(r\) steps without changing the defect length.
A fractional ideal can be scaled into the ring without changing its trace.
Apply \eqref{eq:general} at \(R^{(r)}\) and use \eqref{eq:step} at each
step. For sharpness, take \(p=r+1\) in Proposition~\ref{prop:family}.
Indeed, \(\fm_p=t^nR_{p-1}\) for \(p\ge2\), so the successive blowups
of \(R_p\) are \(R_{p-1},\ldots,R_1\). Here \(h(R_p)=r+d+4\) and the
defect has length \(d\).
\end{proof}

The case \(d=1,n=7\) identifies the relation with the example
of \cite[Theorem~4.2]{LMZ} explicitly. Their ring is \(R_1\) and
their ideal \((t^8,t^9,t^{21})R_1\) is \(tI_1\).
Passing to \(R_2=k+t^7R_1\) gives a ring of minimal multiplicity
whose blowup is \(R_1\). Proposition~\ref{prop:blowup} explains why the
defect persists under this construction.

\section{Unbounded Loewy length at fixed multiplicity}\label{sec:fixed}

A free extension replaces the one-dimensional defect of
Example~\ref{ex:six} by a closed fiber of length \(q\).

\begin{proof}[Proof of Theorem~\ref{thm:fixed}]
Write \((B,\fm_B,k)\) and \(J\) for the ring and ideal of
Example~\ref{ex:six}, using the parameter \(s\) in place of \(t\). Then
\[
    D_B(J)\cong k,\qquad \fm_B^2=s^6\fm_B,\qquad \fm_BJ=s^6J .
\]
Let \(\gcd(q,6)=1\), with \(q\ge1\), and form
\[
      T_q=B[Z]/(Z^q-s^6),\qquad z=Z\bmod (Z^q-s^6),\qquad M_q=JT_q .
\]
The ring \(T_q\) is free over \(B\) on \(1,z,\ldots,z^{q-1}\). The
substitution \(s=t^q,\ z=t^6\) embeds it into \(k[[t]]\), since the
images of the \(q\) summands \(Bz^i\) have supports in distinct residue
classes modulo \(q\). More precisely, the image is
\[
      k[[t^6,t^{13q},t^{14q},t^{16q},t^{21q},t^{23q}]] .
\]
To see surjectivity onto this semigroup ring, separate each series by
its residue class \(6i\bmod q\), \(0\le i<q\). After removing \(t^{6i}\),
the exponents in that class are \(q\) times exponents of \(B\), since
each further block of \(q\) copies of \(t^6\) contributes \(s^6\).

The closed fiber is \(T_q/\fm_BT_q=k[z]/(z^q)\); thus \(T_q\) is local,
with maximal ideal \(\fn=\fm_BT_q+zT_q\). Since \(s^6=z^q\), we have
\[
    \fn^2=z\fn,\qquad
    T_q/zT_q\cong B/s^6B,\qquad
    \ell_{T_q}(T_q/zT_q)=6 .
\]
The element \(z\) is regular, and \(zT_q/z\fn\cong k\). Computing
\(\ell_{T_q}(T_q/z\fn)\) first modulo \(zT_q\) and then modulo \(\fn\)
gives \(\ell_{T_q}(\fn/z\fn)=6\). For \(i\ge1\), multiplication by
\(z^{i-1}\) identifies \(\fn/z\fn\) with \(\fn^i/\fn^{i+1}\).
It follows that \(\edim(T_q)=6\) and
\(\ell_{T_q}(T_q/\fn^{j+1})=1+6j\) for all \(j\ge0\). In particular
\(e(T_q)=6\).

Finally \(B\to T_q\) is flat. For finite modules over the Noetherian
ring \(B\), formation of duals, biduality maps and the image of the
evaluation map commutes with this base change. Thus \(M_q\) is a
self-dual reflexive ideal and
\[
    D_{T_q}(M_q)\cong D_B(J)\otimes_B T_q
        \cong T_q/\fm_B T_q=k[z]/(z^q).
\]
The action of \(\fn\) on this quotient is multiplication by \((z)\).
It has length \(q\) and its Loewy length, the least \(i\) such that
\(\fn^i D_{T_q}(M_q)=0\), is also \(q\). Moreover
\(\fn M_q=zM_q\) by the formula for \(\fm_BJ\); the same filtration
argument as in Proposition~\ref{prop:family} proves that \(M_q\) is
Ulrich. Taking \(q=6j+1\) makes both lengths unbounded.
\end{proof}

\enlargethispage{2\baselineskip}
\section*{Declaration on the use of generative AI}
ChatGPT-6.2 assisted in developing the arguments.


\begin{thebibliography}{9}

\bibitem{CDG}
P.~Campochiaro, M.~D'Anna and P.~A.~Garc\'ia-S\'anchez,
\emph{Reflexive ideals of a numerical semigroup},
\arxivref{2610.06426} [math.AC] (2026).

\bibitem{CDS}
P.~Campochiaro, M.~D'Anna and F.~Strazzanti,
\emph{Some classes of one-dimensional rings characterized by their reflexive
ideals}, Ricerche Mat. \textbf{75} (2026), 941--954.
\doi{10.1007/s11587-026-01060-5}.

\bibitem{DL}
H.~Dao and H.~Lindo,
\emph{Stable trace ideals and applications},
Collect. Math. \textbf{75} (2024), 395--407.
\doi{10.1007/s13348-023-00391-y}.

\bibitem{DMS}
H.~Dao, S.~Maitra and P.~Sridhar,
\emph{On reflexive and \(I\)-Ulrich modules over curve singularities},
Trans. Amer. Math. Soc. Ser.~B \textbf{10} (2023), 355--380.
\doi{10.1090/btran/96}.

\bibitem{LMZ}
H.~Lindo, S.~Maitra and W.~Zhang,
\emph{Trace does not preserve reflexivity},
Collect. Math. (2026), published online 22 May 2026.
\doi{10.1007/s13348-026-00515-0}.

\end{thebibliography}
\end{document}